\documentclass{amsart}
\usepackage{graphicx}
\usepackage{amssymb,amscd,amsthm,amsxtra}
\usepackage{latexsym}
\usepackage{epsfig}
\usepackage{mathtools}
\usepackage{esint}
\usepackage{color}

\usepackage{xcolor}

\usepackage{cancel}
\usepackage[normalem]{ulem}	
\usepackage{soul}
\setul{}{1.5pt} 

\newcommand{\redst}[1]{%
  \bgroup
  \markoverwith{\textcolor{red}{\rule[0.5ex]{2pt}{1.5pt}}}%
  \ULon{#1}%
}

\newtheorem{thm}{Theorem}[section]
\newtheorem{cor}[thm]{Corollary}
\newtheorem{lem}[thm]{Lemma}
\newtheorem{prop}[thm]{Proposition}
\theoremstyle{definition}
\newtheorem{defn}[thm]{Definition}
\theoremstyle{remark}
\newtheorem{rem}[thm]{Remark}
\numberwithin{equation}{section}

\newcommand{\R}{\mathbb R}
\newcommand{\V}{\mathbf V}
\newcommand{\U}{\mathbf U}

\newcommand{\eps}{\epsilon}

\newcommand{\p}{\partial}

\newcommand{\comment}[1]{}

\usepackage{geometry}
 \definecolor{strongmagenta}{RGB}{180,0,180}

\begin{document}

\title[T-junction-Regularity]{Regularity of $T$-junctions in the optimal partition problem}

\author{D. De Silva}
\address{Department of Mathematics, Barnard College, Columbia University, New York, NY 10027}
\email{\tt  desilva@math.columbia.edu}
\author{O. Savin}
\address{Department of Mathematics, Columbia University, New York, NY 10027}\email{\tt  savin@math.columbia.edu}
\author[Shahgholian]{Henrik Shahgholian}
\address{Department of Mathematics, KTH Royal Institute of Technology, SE-10044 Stockholm, Sweden} 

\email{henriksh@kth.se}

\begin{abstract} 
We prove uniqueness of blow-ups for the optimal partition problem  in three dimensions at tetrahedral junctions ($T$-junctions), that is,  at points where one blow-up has tetrahedral symmetry. We then
deduce that, near each such point, the free boundary is a  $C^{1,\alpha}$ deformation of the tetrahedral cone. We also consider points in higher dimensions with a cylindrical tetrahedral blow-up.

\end{abstract}


\maketitle

\section{Introduction}

\subsection{Background}
In this paper we study the regularity of the free boundary of the optimal partition problem, around so-called $T$-junction singularities. Precisely, we consider minimizers of the energy functional  
$$J({\bf U}):= \int_{B_1} |\nabla {\bf U}|^2 dx$$
among all competitors ${\bf U}=(u^1,\ldots, u^N)$ which have non-negative components $u^i \geq 0$   whose positivity sets are pairwise disjoint. In other words, ${\bf U}$ maps  $B_1 \subset \R^n$ to the union of the non-negative coordinate axes in $\R^N$.

Specifically, we minimize $J$ over the class $\mathcal A$ defined as
$$\mathcal A:=\left \{{\bf U} \in H^1(B_1)| \quad u^i \cdot u^j = 0 \quad \mbox{for} \  i \neq j, \quad u^i \geq 0 \right \},$$ 
with prescribed boundary data given by ${\bf \Psi} \in H^1(B_1)$. There is a free boundary associated to this minimization problem, consisting of the union of the boundaries of the positivity sets $\{u^i>0\}$ in $B_1$
that is 
$$\Gamma({\bf U}):= \p\{|{\bf U}|>0\} \cap B_1=\bigcup_i(\partial\{u^i>0\}\cap B_1).$$

This problem has been widely investigated and appears in a variety of contexts: as harmonic maps into singular spaces \cite{GS,S}, as a limit of competition-diffusion models \cite{CTV1,CTV2,CTV4}, optimal partitions for spectral  problems \cite{BBH,CL2,CTV3}, and as double-valued harmonic functions \cite{A,CL1, DLS, SW}. In particular, minimizers are known to be Lipschitz continuous and the free boundary can be decomposed into a regular part consisting of analytic hypersurfaces separating adjacent supports and a singular part at each point of which the blow-ups of $\U$ are homogeneous of degree $\gamma>1$.
For a more detailed explanation, we refer to the recent survey by Ognibene and Velichkov \cite{OV1} and the references therein.

In this paper we are interested in the singular points where the homogeneous blow-up cone corresponds to four non-trivial components with tetrahedral symmetry in $\R^3,$ which we refer to as $T$-junction singularities. It is conjectured that this configuration has least energy amongst cones with four non-trivial components, see \cite{HHT}. 
The free boundary for such a cone consists of the union of the six planar sectors (of $\sim 109^\circ$) generated by pairs of rays from the origin through the vertices of the tetrahedron.

The $Y$-junction singularities which correspond to three domains in $\R^2$ (and free boundary meeting at $120^\circ$ at the origin) were studied in \cite{HHT,OV2,CL3} (uniqueness of blow-ups and regularity of the free boundary). In the recent work \cite{DSS} we established similar results for $Y$-type singularities in a more general setting.

In the context of area-minimizing surfaces the $T$ and $Y$ junction singularities were investigated in the pioneering   work of Jean Taylor \cite{T1, T2}, for hypersurfaces in $\R^3$, and by Leon Simon \cite{Sim} in general dimensions $n\geq 3$.

\subsection{Main results in $\R^3$}
Let ${\bf U}_0$ denote the homogeneous solution with tetrahedral symmetry in $\R^3$ (see Section 2 for the precise definition). 
We say that $x_0 \in \Gamma(\U)$ is a $T$-singular point if some blow-up of $\U$ at $x_0$ coincides, up to an orthogonal change of coordinates, with $\U_0$. 

Precisely, $x_0\in\Gamma(\U)$ is a $T$-singular point if, after fixing the phase labels, there are $r_j\searrow0$ and $R\in O(3)$ such that
$$\frac{\U(x_0+r_jx)}{\|\U\|_{L^\infty(B_{r_j}(x_0))}}
\longrightarrow \U_0(Rx)\qquad\text{locally uniformly in }\R^3.$$ 

The following is our main result.

\begin{thm}\label{main} 
Let ${\bf U}$ minimize $J(\cdot)$ in $B_1 \subset \R^3$ and assume that 
$$|{\bf U}-{\bf U}_0|_{L^\infty (B_1)} \leq  \eps,$$
for some  $\eps \leq \eps_0$, $\eps_0>0$ universal. 
Then, in $B_{1/2}$, 
$${\bf U} \circ \Phi={\bf U}_0,$$ 
with $\Phi : B_{1/2} \to B_1$ a $C^{1,\alpha}$  perturbation of the identity i.e. 
$$\text{$\|\Phi -Id\|_{C^{1,\alpha}}\leq C\eps$ and $D\Phi(0)$ is a multiple of an orthogonal matrix,}$$ for universal constants $C>0$ and $\alpha\in(0,1)$.

In particular, the blow-up is unique at $T$-junction points and the free boundary near such points is a $C^{1,\alpha}$ deformation of the free boundary of ${\bf U}_0.$
\end{thm}

We define $T$-junction points in dimension $n\geq 4$, whenever a blow up (up to rigid motions) is the trivial extension of ${\bf U}_0$ in $\R^n$. Theorem \ref{main} continues to hold in  any dimension, see Theorem \ref{main2}.

\subsection{The approach} We study the free boundary near a $T$-junction by comparing $\U$
with the tetrahedral solution $\U_0$. Away from the four junction rays, we can choose corresponding harmonic 
branches and study their difference. After dividing by the approximation error and passing to the limit, we obtain a double-valued harmonic  function. We study the spectral properties of such functions on the unit sphere and show that the lowest modes are generated only by translations, rotations and dilations of $\U_0$.
We use these terms to choose a better comparison solution on a smaller ball. The remaining  terms have higher homogeneity and hence decay faster at smaller scales.
This gives the improved estimate away from the rays. To extend it to  the whole ball, we use the subharmonicity of the distance between two minimizers. Iterating the estimate gives a unique blow-up and a  rate of convergence. The change of coordinates $\Phi$ is obtained from this rate on successive annuli, where the free boundary consists of smooth interfaces meeting along $Y$-junctions. 
The four $Y$-curves meet at their common endpoint, forming the $T$-junction.

\section{Proof of Theorem \ref{main}}
In this section we prove Theorem \ref{main} by analyzing the linearized equation of ${\bf U}_0$. First we define ${\bf U}_0$ and introduce the space $\mathcal D$ of harmonic functions with nontrivial holonomy around each of the four rays from the origin through the vertices of the tetrahedron.
Then we classify the homogeneous solutions to the linearized equation with homogeneity less than $2$.

\subsection{The solution $U_0$.} 
\begin{figure}[ht] 
\includegraphics[width=0.50 \textwidth]{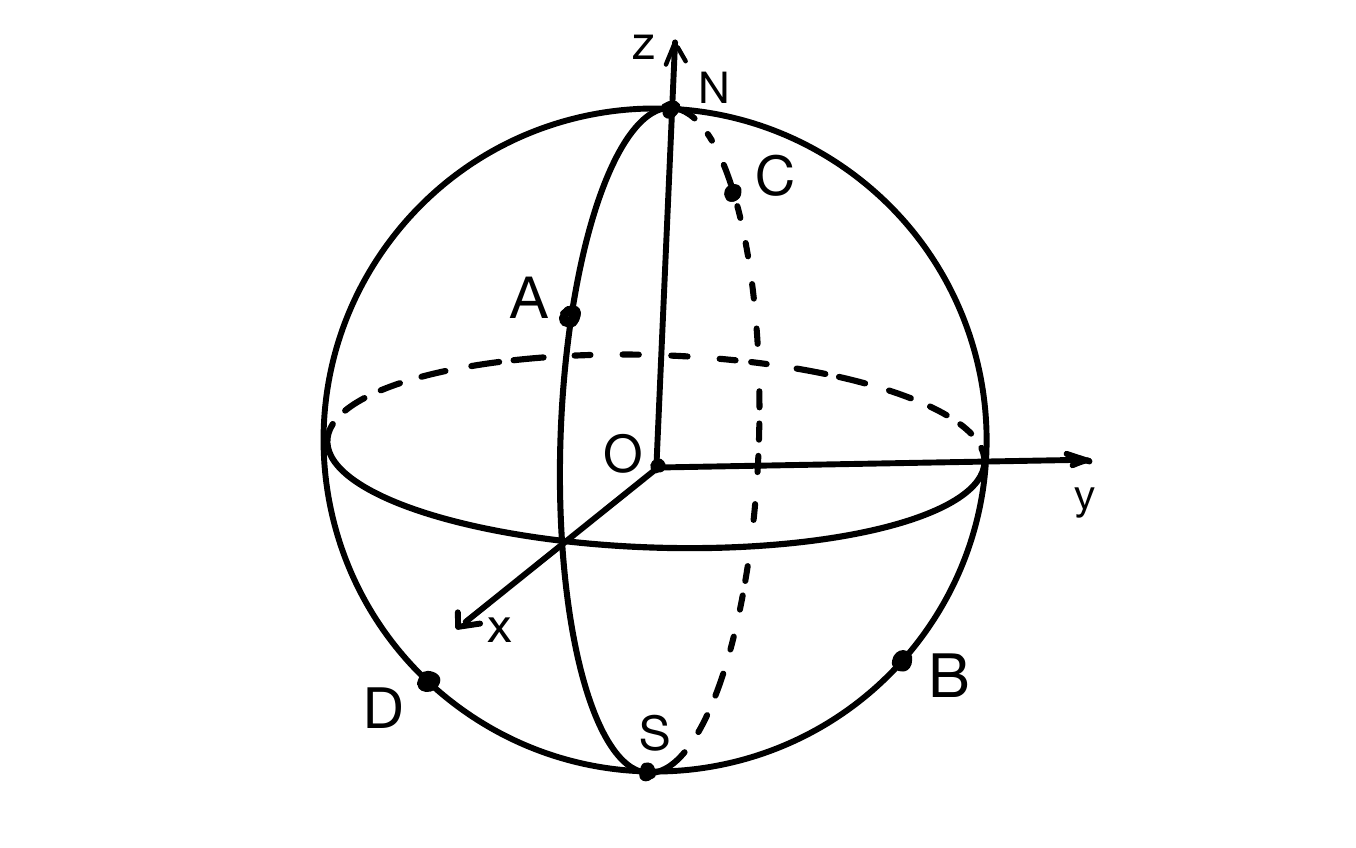}
\caption{ The tetrahedron ABCD} 
   \label{fig1}
\end{figure}

Let $ABCD$ be a regular tetrahedron with vertices on the unit sphere. 
We arrange the coordinate system so that the $x$-axis is given by the direction of $\overrightarrow{CA}$ and the $y$-axis by the direction of $\overrightarrow{DB}$ (see Figure \ref{fig1}).

Let $U_0$ be the first eigenfunction of the Laplace-Beltrami with Dirichlet boundary conditions in the geodesic triangle $ABC$, normalized so that, say $\|U_0\|_{L^\infty}=1$. We extend $U_0$ to the conical region in $\R^3$ generated by the origin $O$ and the triangle $ABC$, to a homogeneous harmonic function of degree $\mu_0,$ $$U_0(rx)=r^{\mu_0} U_0(x), \quad \text{$U_0$ harmonic. }$$  Recall that the homogeneity $\mu_0$ and the first eigenvalue $\lambda_0$ are related by 
$$\lambda_0=\mu_0(\mu_0+1).$$
Since the geodesic triangle is a proper subdomain of a hemisphere, strict domain monotonicity gives $\lambda_0>2$, and we deduce that
$$\mu_0>1.$$

\begin{figure}[ht] 
\includegraphics[width=0.50 \textwidth]{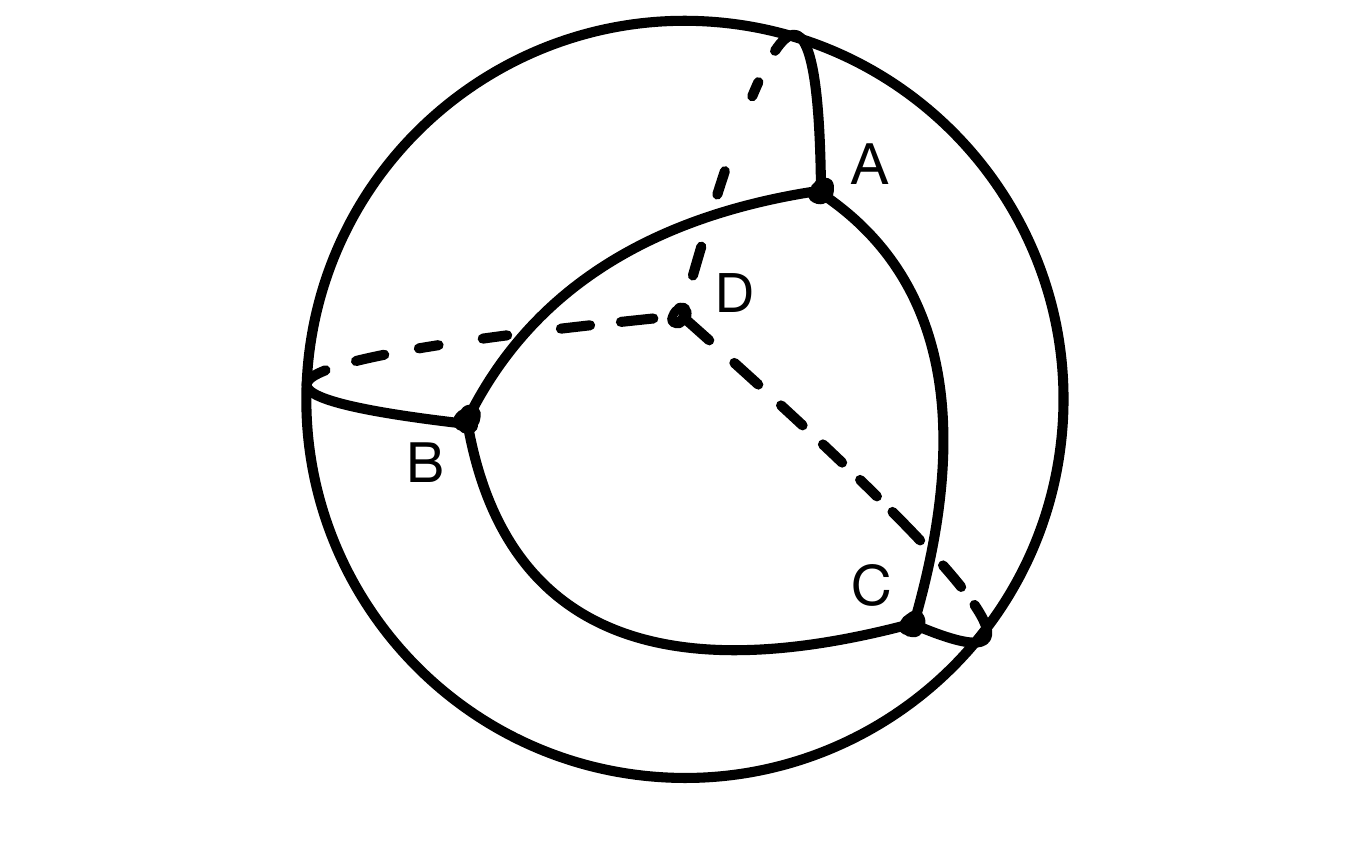}
\caption{The nodal set of $U_0$ on the sphere} 
   \label{fig2}
\end{figure}

We reflect $U_0$ oddly to the other geodesic triangles, and extend it by homogeneity in $\R^3$. This function is harmonic, except on the three two-dimensional angles generated by the origin $O$ and $DA$, $DB$, and $DC.$ On each of these angles $U_0$ vanishes and it is even across.  Now we can glue $U_0$ with $-U_0$ by switching branches across each of these three sectors to obtain a double valued harmonic function with non-trivial holonomy
around each ray, or equivalently on the sphere around each vertex (see Figure \ref{fig2}). 
Non-trivial holonomy around a ray means that when we follow the harmonic branch $U_0$ along a small loop around the ray we end up with $-U_0$ after a full turn (and back to $U_0$ after a second turn). 

Below we give the rigorous definition of the general class of double valued harmonic functions with non trivial holonomy around each ray $OA,OB,OC,$ and $OD$, which we will utilize in the rest of the paper.

We denote by $\widehat{AOD}$ the two-dimensional
convex cone generated by the rays $OA$ and $OD$,
namely
$$ \widehat{AOD}:=\{sA+tD:s,t\geq 0\}.$$
We use the analogous notation for cones generated
by any two of the four rays. Also let us define 
$$\mathcal R_1=OA,\quad\mathcal R_2=OB,\quad\mathcal R_3=OC,\quad\mathcal R_4=OD,\qquad
\mathcal R=\bigcup_{i=1}^4\mathcal R_i,$$
$$\Sigma=\widehat{DOA}\cup\widehat{DOB}\cup\widehat{DOC},
\qquad\Sigma_{\rm reg}=\Sigma\setminus\mathcal R.$$

\begin{defn}[The class $\mathcal D$]
We say that $V \in \mathcal D$ if $V$ is harmonic in $B_1 \setminus \Sigma$ and, for every $p \in \Sigma_{\mathrm{reg}} \cap B_1$, there is a neighborhood $\mathcal N \subset B_1$ of $p$ such that the function
$$
\widetilde V(x) =
\begin{cases}
V(x), & x \text{ lies on one side of } \Sigma \cap \mathcal N, \\
-V(x), & x \text{ lies on the other side}
\end{cases}
$$
extends harmonically to $\mathcal N$.
\end{defn}

A function in $\mathcal D$ can be extended to a double-valued harmonic  function $\{V,-V\}$ with nontrivial holonomy around each ray $OA,OB,OC,OD$.  Conversely, any double-valued harmonic function of the form $\{h,-h\}$ whose only branch rays are $OA,OB,OC,OD$ and with non trivial holonomy around each ray can be identified with an element of $\mathcal D$
by specifying one of the two branches in $B_1\setminus\Sigma$.

Notice that $\mathcal D$ is a vector space. Moreover, directional derivatives of functions in $\mathcal D$ belong to $\mathcal D$, since the harmonic continuation across each cut can be differentiated.

\begin{defn}
We denote by ${\bf U_0}$ the vector valued function induced by $|U_0|$, that is the vector with four non-trivial components 
each equal to $\lvert U_0\rvert$ on its corresponding conical region and zero elsewhere. These four regions are generated by the origin and the faces of the tetrahedron $ABCD$. Any remaining components are identically zero.
\end{defn}

The Almgren frequency formula gives $\mu_0\geq 3/2$, since the frequency centered at $A$  increases from $3/2$ at small scales to $\mu_0$ in the limit at infinity.
Equality would imply homogeneity about both $O$ and $A$, hence translation invariance along $OA$. This rules out equality for the tetrahedral cone,
so $\mu_0>3/2$. We will show later that $\mu_0<2$ (see Proposition \ref{Ex}). Numerical computations give that $\mu_0\sim 1.82$, see  \cite{HHT}.

\subsection{The linearized equation.}
Given $\U,\V\in\mathcal A$, we define $d(\U,\V)$ to be the
intrinsic distance on the union of the non-negative
coordinate axes:
$$
d(\U,\V)=\sum_{i=1}^{N}|u^i-v^i|.
$$
Notice that $d(\U,\V)\sim|\U-\V|$.
We use $d(\U,\V)$ because it is subharmonic when $\U,\V$ are
minimizers of $J(\cdot)$. This was proved, for example, in
Lemma~2.7 of \cite{DSS}, which we restate for convenience.
 
 \begin{lem}\label{dsubharmonic} Let  ${\bf U},{\bf V}$ be minimizers to $J(\cdot)$ in $B_1$. Then $d({\bf U},{\bf V})$ is subharmonic.
 \end{lem}

Let ${\bf U}$ be a minimizer of $J(\cdot)$ in $B_1$ and assume that 
\begin{equation}\label{eq:U-ep}
    d({\bf U},{\bf U}_0) \leq \eps  \hbox{ in }  B_1, 
\end{equation}
where ${\bf U}_0$ is the $\mu_0$-homogeneous solution defined above.

 Then 
$$
\Gamma({\bf U}) \subset \{|{\bf U}_0| <\eps\} \cap B_1,$$ 
and $\Gamma({\bf U}) \cap B_{1-\delta}$ is smooth away from a $\delta$-neighborhood of the rays connecting the origin to one of the vertices (see Proposition 2.3 in \cite{DSS}), and we can let $\delta \to 0$ as $\eps \to 0.$  We denote the rays by ${\mathcal R}_i$, $i \in \{1,\cdots ,4\}$, and 
$$\mathcal R:= \cup_i \mathcal R_i.$$  
Moreover in a neighborhood of any point where $\Gamma({\bf U})$ is smooth, the function given by  $|{\bf U}|$ on one side of $\Gamma({\bf U})$ and  $-|{\bf U}|$ on the other side is harmonic across. Hence $\{|{\bf U}|, -|{\bf U}|\}$ is a double valued harmonic function in $B_{1-\delta} \setminus N_\delta(\mathcal R),$ 
with non-trivial holonomy around each ray, since a loop encircling that ray crosses the three nearby interface sheets once each and hence changes the sign of the branch.

We denote with $U$ the branch of $\{|\U|,-|\U|\}$
which is $\eps$-close to $U_0$.
Precisely, in
$B_{1-\delta}\setminus (\Sigma \cup N_\delta(\mathcal R))$, we
choose the branch $U$ of $\{|\U|,-|\U|\}$ as follows:
Wherever both $\U$ and $\U_0$ are nonzero, let $U$ and $U_0$ have
the same sign if the active component indices of $\U$ and $\U_0$
agree, and opposite signs otherwise.
With this notation, $$|U-U_0|=d(\U,\U_0) \leq \eps,$$ and the following lemma holds.

\begin{lem}\label{L23}
For $\epsilon>0$, let $\U_\epsilon$ be a minimizer of $J(\cdot)$ in $B_1$
and assume that \eqref{eq:U-ep} holds with $\U=\U_\epsilon$.
Let $U_\epsilon$ be the branch of $\{|\U_\eps|,-|\U_\eps|\}$ as above.
Then, up to extracting a subsequence, as $\epsilon\to0$,
$$
\frac{U_\epsilon-U_0}{\epsilon}
\to V,
\quad \text{uniformly on compact subsets of $B_1\setminus\mathcal R$},
$$
with $V\in\mathcal D$ and $|V|\leq1$.
\end{lem}

Next we show that the $L^\infty$ bound on $V$ is sufficient to characterize $V$ uniquely also on the rays, where $|V|$ must vanish continuously. Notice that $|V|$ is well defined as a single valued function. 

\begin{lem}\label{HC}
Let $V \in \mathcal D \cap L^\infty$. 
Then $|V|$ can be extended to a H\"older continuous function
 (locally in $B_1$) which vanishes on $\mathcal R \cap B_1$.
\end{lem}

\begin{proof} 
Let $x_0 \in \mathcal R \cap B_1$ and $\rho>0$ such that $B_\rho(x_0) \subset B_1$. It suffices to show that
$$\|V\|_{L^\infty(B_{\frac \rho 4}(x_0))} \leq (1-c_0) \|V\|_{L^\infty(B_{\rho}(x_0))}$$
for a dimensional constant $0<c_0<1$. Let $y \in B_{\frac \rho 4}(x_0)$ and let $d>0$ denote the distance from $y$ to $\mathcal R,$ achieved at $z \in \mathcal R ,$ say $z \in \mathcal R_1$. Consider the circle $\mathcal C$ of radius $d$, centered at $z$ on the plane perpendicular to $\mathcal R_1$. Then let $\mathcal T \subset B_\rho(x_0)$ be the torus which is the $d/4$ neighborhood 
 of $\mathcal C$. To see that $\mathcal T$ misses the other rays, let $e$ be the unit direction of $\mathcal R_1$. Each other ray has unit  direction $f$ with $e\cdot f=-1/3$. Then the point where $\mathcal C$ intersects the plane
spanned by $e$ and $f$ is at distance at least $d/3$ from that ray.

We view $V$ as a double-valued harmonic function,
or equivalently, as a single-valued harmonic
function on the double cover of $\mathcal T$.
The function changes sign after one turn around
the torus and returns to its original value
after two turns, due to the non-trivial holonomy.

In this setting
$$V^+ \quad \text{is subharmonic}$$
and $\{V^+=0\}$ covers  at least half  the measure of the double torus. Applying the mean value inequality to 
the nonnegative subharmonic function $V^+$,
  (using a Harnack chain) we obtain that 
$$|V^+(y)| \leq (1-c_0) \|V^+\|_{L^\infty(\mathcal T)} \leq (1-c_0) \|V\|_{L^\infty(B_\rho(x_0))},$$ with $c_0>0$ universal.
Applying the same argument to $(-V)^+$ gives
$$
|V(y)| \leq (1-c_0)
\|V\|_{L^\infty(B_\rho(x_0))},
$$
from which the desired claim follows.
\end{proof}

\begin{rem}\label{rems}Notice that if $V \in L^\infty \cap \mathcal D,$ then $|V|$ is a single valued subharmonic function. Hence, if $V$ is continuous up to $\p B_1$, then
\begin{equation}\label{Linfty}\|V\|_{L^\infty(B_{1/2})} + \|V\|_{L^2(B_1)} \leq C \|V\|_{L^2(\p B_1)}. \end{equation}
\end{rem}

\subsection{Expansion} In the next proposition we expand $V$ near the origin in terms of homogeneous solutions up to order $\mu_0 + \delta$ for some $\delta>0$ small, universal.
More precisely,  the proposition  turns the study of homogeneous harmonic functions in three dimensions into an eigenvalue problem on the sphere.

\begin{prop}[Expansion] \label{Ex} Let $V \in L^\infty \cap \mathcal D$
$$V= {\bf m} \cdot \nabla U_0 + p U_0 + {\bf q} \cdot \p_\theta U_0 + O(|x|^{\mu_0+\delta})$$ with $\p_\theta = (\p_{\theta_x}, \p_{\theta_y}, \p_{\theta_z})$ denoting the derivative induced by the rotation around the $x,y$ and $z$ axis respectively. Moreover, $|{\bf m}|, |p|, |{\bf q}| \leq C \|V\|_{L^\infty}$ for some $C>0$ universal, and similarly for the constant in the $O(\cdot).$
\end{prop}
From now on, we denote the expansion above as
\begin{equation}V_{{\bf m}, p, {\bf q}} := {\bf m} \cdot \nabla U_0 + p U_0 + {\bf q} \cdot \p_\theta U_0, \end{equation}
and refer to it as a polynomial with coefficients ${\bf m}, p, {\bf q}$.

In order to prove this proposition we need to study the eigenvalues of double valued harmonic functions in $\mathcal D$ on the unit sphere.
\begin{proof}

Let $W$ be an eigenfunction of the spherical Laplacian in the class
induced by $\mathcal D$. Thus, for some $\mu\ge 0$,
$$
-\Delta_{\mathbb S^2}W=\mu(\mu+1)W,
$$
and its homogeneous extension $r^\mu W(\theta)$ belongs
to $\mathcal D.$

\medskip

\noindent
{\it Claim 1.} If $\mu <\mu_0 +\delta$, for some $\delta>0$ small universal,  then either 
$$\mbox{$\mu=\mu_0-1$ and $W={\bf m} \cdot \nabla U_0$ for some ${\bf m}$,}$$
or 
$$\mbox{$\mu=\mu_0$ and $W=p U_0 + {\bf q} \cdot \p_\theta U_0$ for some $p$, ${\bf q}$.}$$

We decompose $W$ into its even and odd parts with respect to the $x$ variable
$$W_1:=W(x,y,z)-W(-x,y,z)$$
$$W_2:=W(x,y,z)+W(-x,y,z).$$

Let $BD_s$, and $BD_l$ denote the shorter, respectively the longer,  geodesic arcs joining $B$ to $D$.
Then, $W_1$ has the property that it vanishes on $BD_l$ and has Neumann condition on $BD_s$, while $W_2$ satisfies a Neumann condition on $BD_l$ and a Dirichlet condition on $BD_s$ (see Figure \ref{fig3}).
These follow from the even/odd decomposition combined with the change of sign of the chosen branch of $W$ across the cut $BD_s$.

In this way $W$ can be written as a linear combination of $W_1$ and $W_2$ which belong to the same eigenspace as $W$, and in addition have complementary Dirichlet-Neumann boundary conditions on the two geodesic arcs induced by the points $B$ and $D$.

Similarly, we can symmetrize $W_1$ and $W_2$ with respect to the $y$ variable, and decompose them into functions that in addition satisfy complementary Dirichlet-Neumann boundary conditions on the geodesic arcs induced by $A$ and $C$. 

In view of this, it is enough to prove our claim for a (single-valued) eigenfunction $W$ on the fundamental spherical domain $$\Omega:=\p B_1 \cap\{x \ge 0, y \ge 0\},$$ which has complementary Neumann and Dirichlet boundary conditions on the arcs $NA$, $AS$ and $NB$, $BS$ respectively. Here $N$ and $S$ denote the north and south poles.

\begin{figure}[ht] 
\includegraphics[width=0.50 \textwidth]{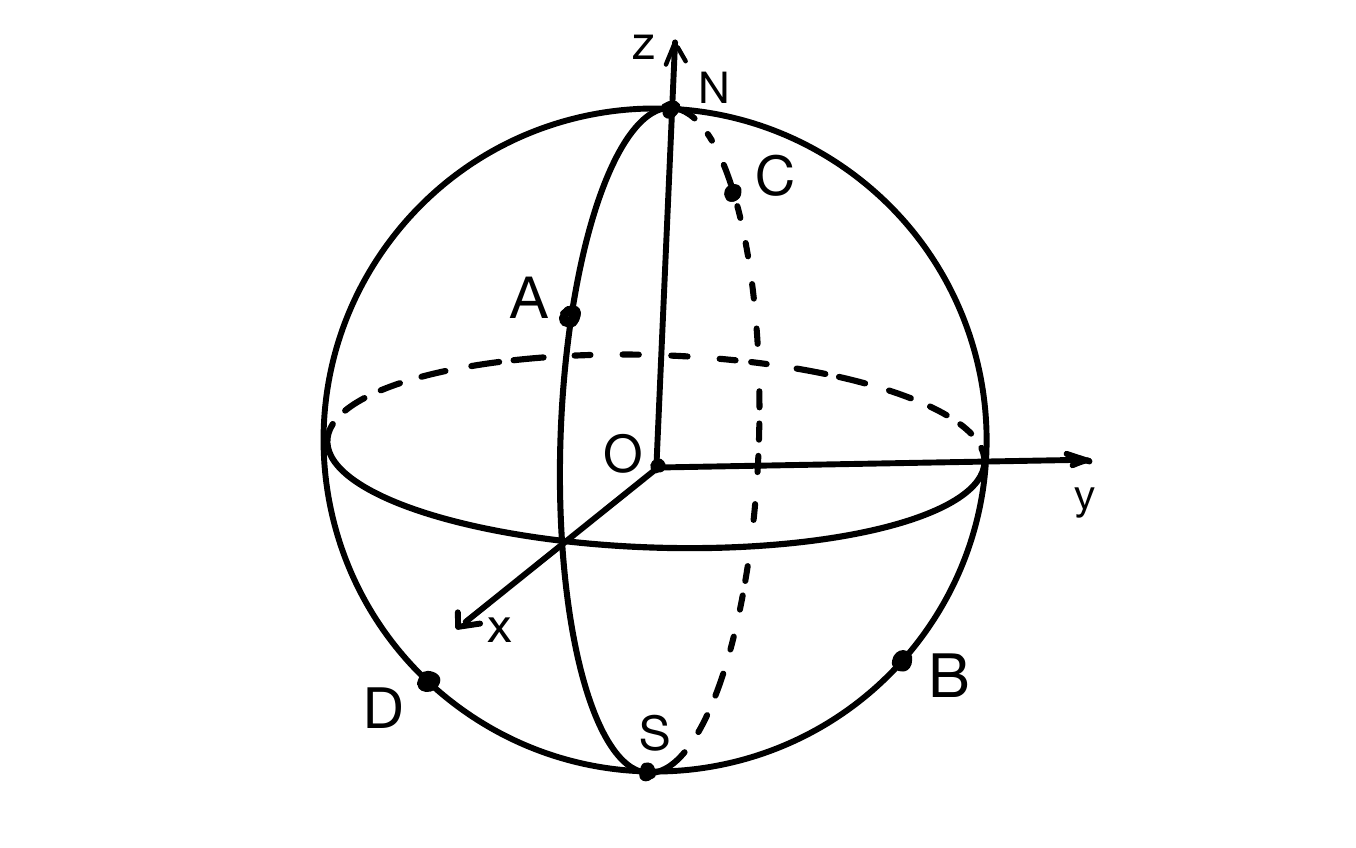}
\caption{ The symmetries with respect to $x$, $y$} 
   \label{fig3}
\end{figure}

We already have such eigenfunctions generated by $U_0$ and its derivatives 
$$\p_{x} U_0, \quad \p_y U_0, \quad \p_{z} U_0 \quad \text{of homogeneity } \mu_0-1$$
$$U_0, \quad \p_{\theta_z} U_0, \quad \p_{\theta_x} U_0, \quad \p_{\theta_y} U_0 \quad \text{of homogeneity $\mu_0$.}$$
Notice that all these functions do not have singularities at $A,B,C, D$ since they vanish continuously at these points. This is because the behaviour of $U_0$ near a vertex is given by $Re(z^{3/2})$ in complex notation.

First we remark that for any boundary conditions involving the combination of arcs as above, the corresponding eigenvalues are greater than the eigenvalues for the Neumann problem on $\Omega$, since the latter is unconstrained.
This claim follows directly from the characterization of the eigenvalues through the min-max formula of the Rayleigh quotients in the appropriate function spaces.

The corresponding Neumann eigenfunction can be extended by reflection to an eigenfunction on the full sphere that is even in $x$ and $y$. The first four such eigenfunctions and corresponding homogeneities are given by:
\begin{align*}
\mu_1=0 &, \quad v_1=1,\\
\mu_2=1 &, \quad v_2=z,\\
\mu_3=2 &, \quad v_3=x^2-y^2,\\
\mu_4=2 &, \quad v_4=\frac 1 2(x^2+y^2) -z^2,
\end{align*} 
and $$\mu_5>2.$$
Thus, at most two, counting multiplicity
homogeneities can be strictly less than $2$ in any of the mixed Dirichlet-Neumann combinations above.

\medskip

\noindent 
{\it Claim 2.} $\p_{\theta_z} U_0$ is the first eigenfunction in $\Omega$ with Dirichlet condition on $NB, AS$ and Neumann on the other two arcs. Moreover, $\mu_0<2.$

\smallskip

Here $\p_{\theta_z}$ represents the angular rotation vector field around the $z$-axis, taken in the counterclockwise direction in the $xy$-plane.

We observe that $\p_{\theta_z} U_0$ is an eigenfunction of
homogeneity $\mu_0.$ On the other hand, $\p_{\theta_z} U_0$ is also an
eigenfunction corresponding to $\Omega$ with Dirichlet boundary conditions
on $NB$ and $AS$ and Neumann on the other two arcs. Indeed,
$\p_{\theta_z} U_0$ must be zero on $NB$ since, by the uniqueness of the first eigenfunction, $U_0$ is symmetric with respect to the $yz$-plane in the triangle $ABC$. Similarly $\p_{\theta_z} U_0=0$ on $AS$ since $U_0$ is symmetric with respect to the $xz$-plane in $ADB$. Also, on the arcs
$AN$ and $BS$ the normal derivative of $\p_{\theta_z} U_0$ vanishes
because $U_0=0$ on these arcs. Then the local harmonic extension of $U_0$ is odd across these arcs, which means that $\p_{\theta_z} U_0$ is even across them.

Moreover, since $U_0=0$ on the arc $AC$ and $U_0>0$ in $ABC$, we obtain $\p_{\theta_z} U_0>0$ on the arc $NA$ by Hopf's lemma. Also,
$U_0=0$ on the geodesic arc $AB_s$ and $\p_{\theta_z} $ points towards the interior of $ABC$ along the whole open arc $AB_s$, hence
$\p_{\theta_z} U_0 > 0$ on the interior of the geodesic arc $AB_s$ again by Hopf's lemma.

By looking in the geodesic triangle $NAB$, we have an eigenfunction $\p_{\theta_z} U_0$ of homogeneity $\mu_0$ which is non-negative on the  boundary. Because this triangle is included in $ABC$ we conclude from the maximum principle that $\p_{\theta_z} U_0>0$ in the interior
of $ANB$.

The maximum principle applies since $\lambda_1^D(NAB)>\lambda_1^D(ABC)$.
The same argument holds by symmetry in $ABS$.

In conclusion, $\p_{\theta_z} U_0$ is the first eigenfunction in $\Omega$ with Dirichlet condition on $NB, AS$ and Neumann on the other two arcs. Therefore its homogeneity is strictly less than $2$, the homogeneity of the first Dirichlet eigenfunction $xy$ of $\Omega$.
The inequality is strict because $xy$ has nonzero normal derivative on $AN$.

Thus, $\mu_0<2,$ which proves Claim 2. 

Since the first eigenvalue of this mixed problem is simple, the homogeneity corresponding to its  second eigenvalue is strictly greater than $\mu_0$.

\medskip

We now list the first two homogeneities and corresponding  eigenfunctions for each of the four sets of boundary conditions shown in Figure~\ref{fig4}. The  symmetries of $U_0$ determine the boundary conditions satisfied by $U_0$ and its derivatives. In the first three  cases, the two homogeneities listed below are both less than $2$ and hence are the first two by the preceding eigenvalue count. The fourth  case follows from Claim~2.

\begin{figure}[ht] 
\includegraphics[width=0.95 \textwidth]{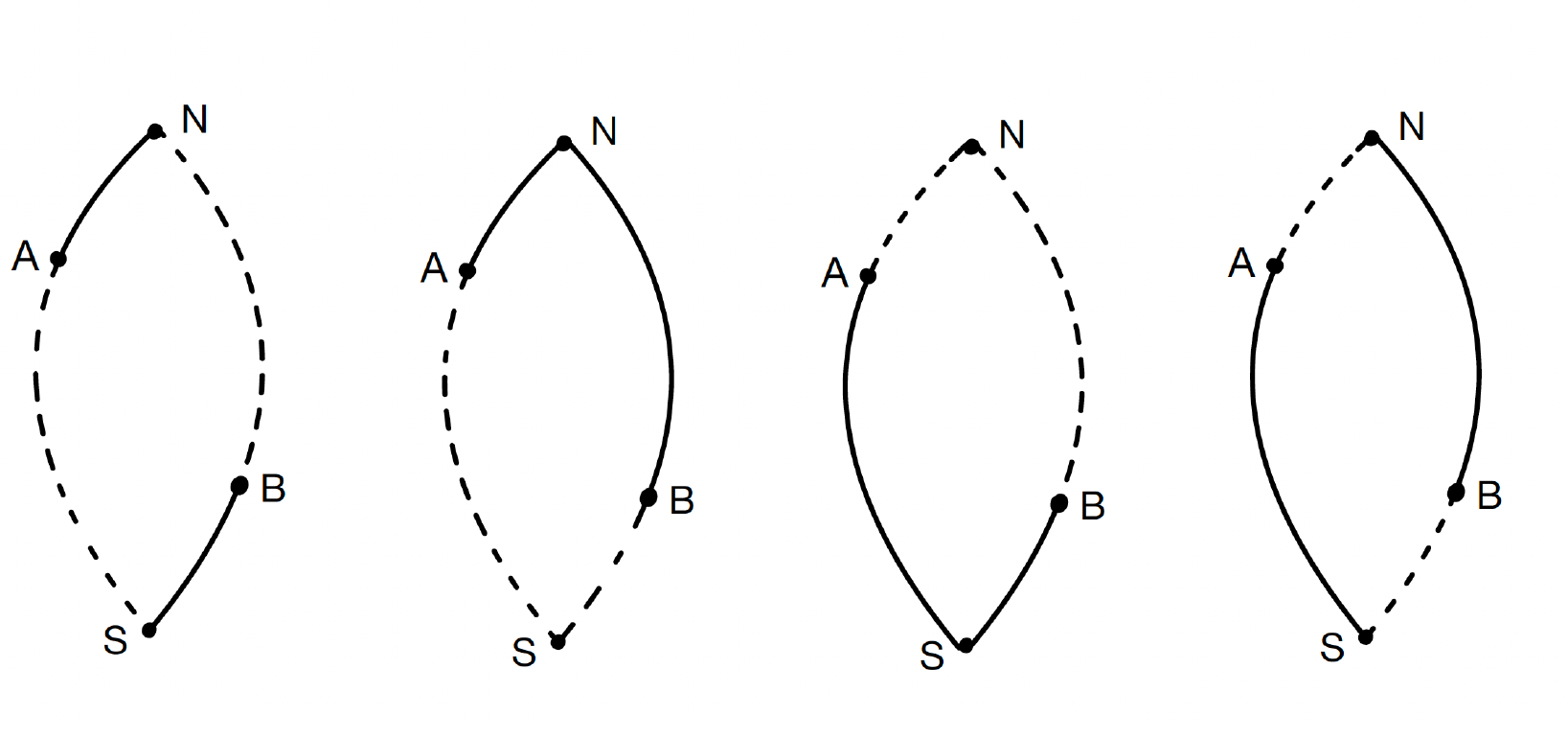}
\caption{ The possible configurations with complementary Dirichlet-Neumann boundary conditions on $\Omega$} 
   \label{fig4}
\end{figure}

\medskip

1) Dirichlet on $NA$ and $BS$, Neumann on $NB$ and $AS$ : 
$$\mbox{$\p_z U_0$ homogeneous of degree $\mu_0 -1$ and $U_0$ homogeneous of degree $\mu_0.$}$$

\medskip

2) Dirichlet on $NA$ and $NB$, Neumann on $AS$ and $BS$: 
$$\mbox{$\p_x U_0$ homogeneous of degree $\mu_0 -1$ and $\p_{\theta_y}U_0$ homogeneous of degree $\mu_0.$}$$

\medskip

3) Dirichlet on $AS$ and $BS$, Neumann on $NA$ and $NB$: 
$$\mbox{$\p_y U_0$ homogeneous of degree $\mu_0 -1$ and $\p_{\theta_x}U_0$ homogeneous of degree $\mu_0.$}$$

\medskip

4) Dirichlet on $NB$ and $AS$, Neumann on $NA$ and $BS$: 
$$\mbox{$\p_{\theta_z} U_0$ homogeneous of degree $\mu_0 $ and $W^*$ homogeneous of degree $\geq \mu_0+\delta$,}$$
 for some $\delta>0$ universal, where $W^*$ denotes a second
eigenfunction of this mixed problem.

\medskip

Decreasing $\delta$ if necessary, we may assume that
$\mu_0+\delta\leq 2$.
In conclusion either $\mu \geq \mu_0+\delta$ or 
$$\mu=\mu_0-1 \quad \mbox{ and} \quad  W \in span \left\{\p_x U_0, \p_y U_0, \p_z U_0 \right\}$$
 or 
 $$\mu=\mu_0 \quad \mbox{ and} \quad W \in span \left \{U_0, \p_{\theta_z} U_0, \p_{\theta_x} U_0, \p_{\theta_y} U_0 \right\},$$
 which proves Claim 1.
 
 \medskip

Now the result follows by standard Fourier decomposition, using the eigenfunctions of the Laplacian on the unit sphere. We consider the spaces 
$$H^1_{\mathcal D}(\p B_1) \quad \mbox{and} \quad
L^2_{\mathcal D}(\p B_1)$$
consisting, respectively, of $H^1$ and $L^2$ functions on
the double cover of $\p B_1$ branched at $A,B,C,D$ that change sign
under interchange of the two sheets.
Equivalently, we consider single valued functions $W \in H^1(\p B_1\setminus \{AD, BD, CD\})$ which have the property that the function that equals  $W$ on one side of one of the long the geodesic arcs $AD, BD, CD$ and $-W$ on the other side, belongs to $H^1_{loc}(\p B_1).$

The eigenvalues of the Laplacian are given by the 
min--max principle for the Rayleigh quotient
$$
\lambda_m :=
\min_{\mathcal V_m}\max_{0\ne W\in\mathcal V_m}
\frac{\int_{\p B_1}|\nabla W|^2}{\int_{\p B_1}W^2},
\qquad \lambda_m=\mu_m(\mu_m+1),
$$
over all $\mathcal V_m$, $m$-dimensional subspaces of $H^1_{\mathcal D}(\p B_1),$ with their corresponding eigenfunctions $W_m$ which are taken orthonormal in $L^2_{\mathcal D}(\p B_1)$.

Without loss of generality we may assume that $V$ is continuous up to $\p B_1$, otherwise we may perform a dilation of the domain by a small factor. Given $V \in C^0_{\mathcal D}(\p B_1)$, we write the Fourier expansion relative to $W_m$, $$V= \sum_m a_m W_m \quad \text{in $L^2_{\mathcal D}(\p B_1)$}.$$
Then, since $r^{\mu_m} W_m \in \mathcal D \cap L^\infty$, our solution $V$ is given by 
$$V= \sum_m a_m r^{\mu_m}W_m \quad \text{in $L^2_{\mathcal D}(B_{1}),$}$$
where we used \eqref{Linfty} to extend the $L^2$ convergence of the boundary data to the $L^2$ convergence in the interior.

The equality holds in $L^2_{\mathcal D}(\p B_\rho)$ as well due to the same reason, see Remark \ref{rems}.
Then
$$\|(V-V_{{\bf m},p, {}\bf q})(\rho x)\|_{L^2( \p B_1)} \le \|V\|_{L^2(\p B_1)}  \, \rho^{\mu_0+\delta},$$
and $L^2(\p B_1)$ on the left hand side can be replaced up to a multiplicative factor by $L^\infty(B_{1/2})$, by applying \eqref{Linfty} to the rescaled remainder
$(V-V_{{\bf m},p,{\bf q}})(\rho\,\cdot)$.

This gives the desired conclusion.

\end{proof}

\begin{cor}\label{tt}\label{expandV1}
There exists a small universal constant $\rho>0$ such that, for every
$V\in\mathcal D$ with $\|V\|_\infty\leq 1$, there is a function
$V_{\mathbf m,p,\mathbf q}$ with universally bounded coefficients
satisfying
\begin{equation}
    \bigl|V-V_{\mathbf m,p,\mathbf q}\bigr|
    \leq \frac{1}{8}\rho^{\mu_0}
    \quad \text{in } B_{2\rho}.
\end{equation}
\end{cor}

 \subsection{Improvement of flatness} Now we can state and prove our improvement of flatness result.

\begin{prop}[Improvement of Flatness]\label{IF} There exists universal constants  $\eps_0, \rho > 0$, such that if ${\bf U}$ minimizes $J(\cdot)$, in $B_1$ and for $\eps \leq \eps_0$
$$d({\bf U}, {\bf U}_0) \leq \eps,  \quad \text{in $B_1$}$$
then $$d({\bf U},\tilde {\bf U}_0) \leq \frac \eps 2 \rho^{\mu_0} \quad \text{in $B_\rho(\eps \bf m)$},$$ with $\tilde {\bf U}_0$, a rotation by $\eps q$ and translation by $\eps {\bf m}$ of $(1+\eps p){\bf U}_0,$ with $|\bf m|, |p|$ and $|q| \leq C.$
 \end{prop} 

 We remark that $(1+\eps p){\bf U}_0$ coincides with the dilation of factor $(1+\eps p)^{-1/\mu_0}$ of ${\bf U_0}$ due to the homogeneity of ${\bf U}_0$.

\begin{proof} We argue by compactness. Assume the conclusion does not hold for a sequence of $\eps\to 0$. Then, by Lemma \ref{L23}, the rescaled double-valued function $$V_\eps:= \frac{U - U_0}{\eps}$$ converges uniformly on compact subsets of $B_1 \setminus \mathcal R$, to a function $V \in \mathcal D$  with $\|V\|_{L^\infty} \leq 1.$ We now apply Corollary  \ref{tt} and conclude that  
\begin{equation} |V_\eps- V_{-{\bf m},p,{\bf q}}|\leq \frac 1 4 \rho^{\mu_0} \quad \text{in $B_{2\rho}$,}\end{equation} for a polynomial $V_{-{\bf m},p,{\bf q}}$ with universally bounded coefficients. Below we check that ${\bf U}$ satisfies the conclusion of the proposition and reach a contradiction.

Using that $U_0$ is smooth in $\mathcal N_\eta$ we find that

$$\frac{\tilde{U}_{0} - U_0}{\eps} = - {\bf m} \cdot  \nabla U_0 + {\bf q}\cdot \p_{\theta} U_0 + p U_0 + O(\eps)$$
$$ = V_{{-\bf m}, p,{\bf q}} + O(\eps)$$
with the constants for $O(\eps)$ depending on $\eta.$ In conclusion, as double-valued functions,

$$|U -\tilde{U}_{0}| \leq \frac \eps 3 \rho^{\mu_0} \quad \text{in $B_{2\rho} \cap \mathcal N_\eta$}$$
By the choice of signed branches, 
$$d({\bf U},\tilde {\bf U}_{0}) \leq \frac \eps 3 \rho^{\mu_0} \quad \text{in $B_{2\rho} \cap \mathcal N_\eta$.}$$

On the other hand since ${\bf U}_0$ is Lipschitz we have
$$d( {\bf U}_0, \tilde {\bf U}_0) \leq C\eps, \quad \quad d({\bf U}, {\bf U}_0) \leq \eps,$$
and deduce that 
$$d({\bf U}, \tilde {\bf U}_0) \leq C\eps \quad \text{in $B_1$.}$$
In conclusion, the subharmonic function  $$\frac 1\eps d({\bf U}, \tilde {\bf U}_0)$$ on $\p B_{2\rho}$ is less than $ \frac 1 3 \rho^{\mu_0} $ in $\mathcal N_\eta$ and less than a constant $C$ outside $\mathcal N_\eta.$ By comparing it with the harmonic function with boundary data given by these upper bounds,  we conclude that 
$$d({\bf U}, \tilde {\bf U}_0)\leq \frac \eps 2 \rho^{\mu_0} \quad \text{in $B_{\frac 32\rho}$,}$$ provided that $\eta$ is chosen small universal (depending on $\rho$.) 

The Proposition is proved since
$B_\rho(\eps {\bf m})\subset B_{3\rho/2}$ for all small $\eps$.

\end{proof}

Iterating this result we obtain that:
\begin{thm}[Uniqueness of blow-up at $T$-singularities]\label{Uniq} Let ${\bf U}$ be a minimizer of $J(\cdot)$, in $B_1$ such that
$$d({\bf U},{\bf U}_0) \leq \eps  \quad \text{in $B_1$,}$$ 
with $\eps \leq \eps_0$, for some $\eps_0$ universal.

Then after a translation of ${\bf U}$ by $\eps  {\bf \tilde m}$, a rotation by $\eps \tilde {\bf q}$, and multiplication by $(1+\eps \tilde p)$, we have
\begin{equation}\label{3/2}
d({\bf U}, {\bf U}_{0}) \leq C\eps |x|^{\mu_0+\alpha} \quad \text{in $B_{1/2}$},
\end{equation} 
with $|\tilde {\bf m}|, |\tilde p|$ and $|\tilde {\bf q}| \leq C,$ with $\alpha>0$ small and $C$ large, universal constants.
 \end{thm}

\begin{proof}[Proof of Theorem \ref{main}] 

By Theorem \ref{Uniq}, after a translation, a rotation and a dilation, all of order $O(\eps)$, we may assume that \eqref{3/2} holds in $B_{3/4}$. After rescaling any ball of radius $r$ to one of unit size, \eqref{3/2} gives
an error of order $\eps r^\alpha$. We use the regular-interface and the $Y$-junction regularity to obtain exact changes of variables  with $C^{1,\alpha}$ norm bounded by $C \eps$.

We sketch the construction of such a change of variable $\Phi$. For this we use two overlapping conical regions, one close to $\mathcal R$ and the other away from it, and provide a choice of $\Phi$ in each of them. Then we use a cutoff function in the spherical variable to glue the two constructions. 

Let $$\mathcal C_1=\{t \omega| \quad t>0, \quad \omega \in \p B_1, \quad d(\omega,\mathcal R) < 2 \eta\},$$
and
$$\mathcal C_2=\{t \omega| \quad t>0, \quad \omega \in \p B_1, \quad d(\omega,\mathcal R) > \eta\},$$
be the two conical regions, with $\eta>0$ a small universal constant.

By using the local regularity of $Y$-junctions from \cite{DSS} near $\mathcal R$, we obtain the existence of $\Phi_1$ defined in $\mathcal C_1$ such that
 $${\bf U}\circ \Phi_1= {\bf U}_0, \quad \|\Phi_1 - Id\|_{C^{1,\alpha}(\mathcal C_1 \cap B_{1/2})} \le C \eps, \quad \quad \lim_{x \to 0} D \Phi_1 = I, \quad \lim_{x \to 0}\Phi_1=0.$$ 
In $\mathcal C_2$ we use that $\nabla U_0 \ne 0$, and we simply choose $\Phi_2 -Id$ as a scalar multiple of $\nabla U_0(x)$.  
Then \eqref{3/2} gives
$${\bf U}\circ \Phi_2= {\bf U}_0, \quad \|\Phi_2 - Id\|_{C^{1,\alpha}(\mathcal C_2 \cap B_{1/2})} \le C \eps, \quad \quad \lim_{x \to 0} D \Phi_2 = I, \quad \lim_{x \to 0}\Phi_2=0.$$ 

Finally, in the region $\mathcal C_1 \cap \mathcal C_2$, since $\nabla U_0$ is not degenerate, we can interpolate between $\Phi_1$ and $\Phi_2$ using a cutoff function in the variable $\omega$. Precisely, after composing with $\Phi_2^{-1}$ on the left, this amounts to finding an interpolation map between the identity map $Id$ and $\Psi:=\Phi_2^{-1} \circ \Phi_1$ along the level sets of $U_0$, which are smooth. Notice that by construction, $x$ and $\Psi(x)$ lie on the same level set of $U_0$, and $\Psi$ is a $C^{1,\alpha}$ deformation of $Id$ of error $O(\eps)$.
For a parameter $t \in [0,1]$ we can simply interpolate between the points $x$ and $\Psi(x)$ by projecting $(1-t)x + t \Psi(x)$ onto the level set of $U_0$ to which $x$ belongs.
In our case the parameter $t$ is given by a cutoff function in the $\omega$ variable. One can check that the properties of $\Phi_1$ and $\Phi_2$ above continue to be satisfied by the interpolation map constructed.

\end{proof}

  \section{Higher dimensions} The results of the previous section can be extended without much difficulty to general dimensions $n\geq 4$. We follow the same strategy we used for the $Y$-singularities in \cite{DSS} and only sketch some of the details. 
  
  We denote points in $\R^n$ by $$x=(x', x'') \quad\mbox{with} \quad x'=(x_1,x_2,x_3), \quad x''=(x_4, \ldots, x_n),$$
  and let $\mathcal C_r$ be the cylinder in the corresponding dimensions $$\mathcal C_r:= B_r' \times B_r''.$$

 We still denote by ${\bf U}_0$ the trivial extension of ${\bf U}_0$ from $\R^3$ to $\R^n$:
 $${\bf U}_0(x)= {\bf U}_0(x').$$

 \begin{defn}  Let ${\bf U}$ be a minimizer of $J(\cdot)$. We say that $0 \in \Gamma({\bf U})$ is a $T$-singularity if it has ${\bf U}_0$ as a blow-up. Precisely, we assume that for a sequence of  $r\to0$ 
$$\lim_{r\to0} \frac{{\bf U}(rx)}{\|{\bf U}\|_{L^\infty(B_r)}} $$
converges uniformly on compact sets to a rotation of ${\bf U}_0$.
\end{defn}
 
According to our definition, a $T$-singular free boundary point could have different blow-up profiles along different subsequences $r \to 0$.  
However we prove the uniqueness of blow-ups at such points. Precisely, our main result is as follows.

\begin{thm}\label{main2} Let ${\bf U}$ minimize $J(\cdot)$ in $\mathcal C_1 \subset \R^n$ ($n \geq 4$)
and assume that 
$$|{\bf U}-{\bf U}_0| \leq \eps,$$ for some  $\eps \leq \eps_0$, $\eps_0>0$ universal. 
Then, in $\mathcal C_{1/2}$, 
$${\bf U} \circ \Phi={\bf U}_0,$$ with $\Phi$ a $C^{1,\alpha}$ perturbation of the identity i.e. $$\text{$\|\Phi -Id\|_{C^{1,\alpha}}\leq C\eps,$ and $D\Phi(0)$ is a multiple of an orthogonal matrix.}$$ In particular, the blow-up is unique at $T$-junction points and the free boundary near such points is a $C^{1,\alpha}$ deformation of the free boundary of ${\bf U}_0.$
\end{thm}

The proof follows the same lines as in the 3D case. The main difference is in the expansion of the double-valued harmonic functions $V \in \mathcal D(\mathcal C_1)$. Here $\mathcal D(\mathcal C_1)$ consists of the double-valued harmonic functions that in each slice $B_1' \times \{y''\}$ with $y'' \in B''_1$, have non-trivial holonomy  around each of the rays in $\mathcal R \times \{y''\}$. 

First we state the H\"older continuity of bounded solutions up to the singular set $\mathcal R \times B_1''$. The proof remains the same as in Lemma \ref{HC}.  The circle $\mathcal C$ lies in a fixed $x''$-slice, and the  Harnack chain uses $n$-dimensional balls lifted to the double cover of its tubular neighborhood in $\R^n$.

\begin{lem}\label{extendnew} Let $V \in \mathcal D(\mathcal C_1) \cap L^\infty$ with $\|V\|_{L^\infty} \le 1$. 
Then, for some $\alpha>0$ small,  
\begin{equation}\label{V0new}|V(x)| \leq C |d_{x'}|^\alpha \|V\|_{L^\infty} \quad \mbox{in} \quad \mathcal C_{1/2}\end{equation}
where $d_{x'}$ denotes the distance from $x'$ to $\cup \, r_i$. Hence $V$ can be extended continuously on the set $\mathcal R \times B_1''$ with zero value. Moreover, 
\begin{equation}\label{complete}
    \|V\|_{C^{\alpha}(\mathcal C_{1/2})} \leq C \|V\|_{L^\infty(\mathcal C_1)}.
\end{equation}

\end{lem}

Next we obtain the asymptotic expansion of a bounded double-valued harmonic function near the origin.

\begin{lem}[Expansion]\label{expandV2} 
Let $V \in \mathcal D(\mathcal C_1) \cap L^\infty$ with $\|V\|_{L^\infty} \le 1$. 
Then, 
\begin{equation}\label{Vx}V(x)=({\bf m}+ M x'') \cdot \nabla U_0 + p U_0 + {\bf q} \cdot \p_\theta U_0 + O(|x|^{\mu_0+\delta}),\end{equation}
where $M$ is a linear map from the $x''$ to the $x'$ variables, and $\|M\|$, $|{\bf m}|, |p|$ and $|{\bf q}|$ are universally bounded.
\end{lem}


\begin{proof} Translations in $x''$ preserve the class $\mathcal D$ locally. 
Thus, by using discrete differences and iterating \eqref{complete} we obtain that all the $x''$-derivatives satisfy \eqref{complete}, that is 
\begin{equation}\label{completeder}
    \|D^k_{x''}V\|_{C^{\alpha}(\mathcal C_{1/2})} \leq C(k) \|V\|_{L^\infty(\mathcal C_1)}.
\end{equation}
This means that $V(x',0)$ is a double-valued function in $B_1'$ that satisfies 
\begin{equation}\label{9}
\Delta_{x'} V= \Phi  \quad \text{in $B_1' \setminus \cup \, r_i$,}
\end{equation}
and $$\Phi=-\Delta_{x''} V(x',0), \quad \quad |\Phi| \le C.$$

\noindent
{\it Claim:} Solutions to \eqref{9} satisfy the same expansion as solutions to the homogeneous problem (that is $\Phi=0$) with an error of order $O(|x'|^{\mu_0+\delta}),$ and $\mu_0+\delta<2$.   

Indeed, when we compare in $B_r'$ our solution with the solution to the homogeneous problem and the same boundary data on $\p B'_r$, their difference is bounded by $Cr^{2}\|\Phi\|_{L^\infty} \leq Cr^{\mu_0+\delta}$ by the maximum principle. 
This is because the absolute value of the difference, which is single-valued, has Laplacian bounded below by $-\|\Phi\|_{L^\infty}$. 
This means that the Campanato method of successive iterations gives the desired claim.

Therefore, (see Proposition \ref{Ex}),
$$V(x',0)=V_{{\bf m}, p, {\bf q}} + O(|x'|^{\mu_0+\delta}).$$ In the same way, by the translation invariance, also the derivatives in the $x''$ direction have a similar expansion, hence 
$$D_{x''}V(x',0)= \nabla U_0 \cdot M + O(|x'|^{\mu_0-1+\delta}),$$ for some linear map $M$ from the $x''$ to the $x'$ variables. Since 
$$\|D_{x''}^2V\|\le C,$$ we can integrate in the $x''$-direction and obtain the desired expansion.
\end{proof}

The improvement of flatness Proposition \ref{IF} continues to hold in the $n$-dimensional setting. 

\begin{prop}[Improvement of Flatness in dimension $n\geq 4$]\label{IFgeneraln}
There exists $\eps_0, \rho$ universal, such that if ${\bf U}$ minimizes $J(\cdot)$, in $\mathcal C_1$ and for $\eps \leq \eps_0$
$$d({\bf U}, {\bf U}_0) \leq \eps,$$
then $$d({\bf U},\tilde {\bf U}_0) \leq \frac \eps 2 \rho^{\mu_0} \quad \text{in $\mathcal C_\rho(\eps \bar{\bf m})$},$$ with $\tilde {\bf U}_0$  a rigid motion in $\R^n$ (a rotation $O_{\eps A}$ and translation by $\eps \bar {\bf m}$) of $(1+\eps p){\bf U}_0$  and $|A|,|\bar {\bf m}|,|p| \leq C$, $C$ universal. 
\end{prop}

The proof is the same as before. We only need to check that the
leading terms in Lemma \ref{expandV2} arise from a rigid motion
of the rescaled profile $(1+\eps p)U_0$.

Indeed, given ${\bf m},M,{\bf q}$ from the expansion, choose the
antisymmetric $3\times 3$ matrix $Q$ so that
$(Qx')\cdot\nabla_{x'}U_0={\bf q}\cdot\p_\theta U_0$, and set
$$
\bar{\bf m}=-({\bf m},0), \qquad
A=\begin{pmatrix} Q & M \\ -M^T & 0 \end{pmatrix}.
$$
Let $O_{\eps A}$ be the orthogonal transformation
near $I$ in the direction of $A$,
$$ O_{\eps A}=I+\eps A+O(\eps^2). $$
Then, on each local branch away from the branch set,
$$
\tilde U_0(x) =(1+\eps p)U_0\bigl(O_{\eps A}(x-\eps\bar{\bf m})\bigr)
=U_0(x)+\eps\nabla U_0(x)\cdot(-\bar{\bf m}+Ax)
+\eps pU_0(x)+o(\eps).
$$
Since $U_0$ depends only on $x'$, we conclude that
$$
\frac{\tilde U_0-U_0}{\eps}
=({\bf m}+Mx'')\cdot\nabla_{x'}U_0
+pU_0+{\bf q}\cdot\p_\theta U_0+o(1)
$$
as $\eps\to0$, locally uniformly on each such branch.

Now Theorem \ref{main2} follows from Proposition \ref{IFgeneraln}
as in the previous sections.

{\bf Acknowledgments.} Ovidiu Savin was supported by NSF grant nr. DMS 2349794; Henrik Shahgholian was
supported by Swedish Research Council, grant nr. 2025-03740.

\end{document}